\documentclass[11pt,a4paper]{amsart}
\usepackage{xcolor}

\usepackage[margin=27mm]{geometry}
\usepackage{amsmath,amssymb,amsthm,mathtools}
\usepackage[hidelinks]{hyperref}
\allowdisplaybreaks[2]
\newtheorem{theorem}{Theorem}[section]
\newtheorem{proposition}[theorem]{Proposition}
\newtheorem{lemma}[theorem]{Lemma}
\newtheorem{corollary}[theorem]{Corollary}
\theoremstyle{definition}
\newtheorem{example}[theorem]{Example}

\newcommand{\Z}{\mathbb Z}
\newcommand{\Q}{\mathbb Q}
\newcommand{\F}{\mathbb F}
\newcommand{\E}{\mathcal E}
\newcommand{\A}{\mathcal A}
\newcommand{\N}{N}
\newcommand{\NL}{N_L}
\newcommand{\NR}{N_R}
\newcommand{\id}{\operatorname{id}}
\newcommand{\im}{\operatorname{Im}}
\newcommand{\hd}{\operatorname{hd}}
\newcommand{\hofib}{\operatorname{hofib}}
\title[Secondary Relative Self-Closeness Numbers]
{Secondary Relative Self-Closeness Numbers of Maps
	and Their Realization in Fibrations and Cofibrations}
\begin{document}
	\author{Yang Bai}
	\address{School of Mathematical Sciences,
		Nankai University,
		Tianjin 300071, People's Republic of China}
	
	\email{1687694204@qq.com}
	
	\author{Xiugui Liu}
	\address{School of Mathematical Sciences and LPMC,
		Nankai University,
		Tianjin 300071, People's Republic of China}
	
	\email{xgliu@nankai.edu.cn}
	
	\author{Chaoshun Yang}
	\address{School of Mathematical Sciences,
		Nankai University,
		Tianjin 300071, People's Republic of China}
	
	\email{1296736185@qq.com}

\begin{abstract}
In this paper, we study the bounds and realization problems of the secondary relative self-closeness
number of a map in fibrations and cofibrations.
For a homotopy fibration $F\to E\xrightarrow{p}Y$ of simply
connected CW complexes, we prove the sharp upper bound
$N_R(p)\leq N(F)+1$ and establish a rigidity theorem which
implies that $N_R(p)=0$ whenever the fiber and base have
finite CW homotopy type.
For maps between simply connected rational spaces of finite rational type, we describe $N_R(f)$ in terms of minimal Sullivan models, establish an upper bound using the rational Hurewicz homomorphism, and obtain an exact formula in terms of proper homotopy retracts through which $f$ factors.
We then completely determine the possible finite values of
$(N(F),N_R(p))$ for both finite CW complexes and CW complexes
of finite type.
For a cofibration sequence $B\xrightarrow{i}X\xrightarrow{q}C$
of simply connected finite CW complexes, we solve the
simultaneous realization problem for the triples
$(N(B),N_L(q),N_R(q))$ and the realization problem for the
pairs $(N(C),N_R(i))$.
In particular, neither $N_L(q)$ nor $N_R(q)$ admits an upper
bound depending only on $N(B)$.
\end{abstract}
\maketitle

\section{Introduction}

For a based CW complex $X$, let $\E(X)$ be the group of homotopy classes of self-homotopy equivalences of $X$. Choi and Lee \cite{CL} introduced the self-closeness number $\N(X)$, the least nonnegative integer $k$ such that any self-map inducing isomorphisms on homotopy groups through degree $k$ is a homotopy equivalence. Comparisons of the self-closeness numbers of spaces in cofibration and fibration sequences were studied by Oda and Yamaguchi \cite{OY17,OY18,OY20}. Yamaguchi \cite{Y} introduced the relative self-closeness
number of a map by considering self-maps of its source
that preserve the homotopy class of the given map.
Ren \cite{Ren} considered the corresponding condition
on self-maps of the target and introduced the secondary
relative self-closeness number.

To compare two relative self-closeness numbers we use the following notation. For $f:X\to Y$ and $k\geq0$, set
\begin{align*}
\A_L^k(f)&=\{[h]\in[X,X]:fh\simeq f,\ \pi_j(h)\text{ is an isomorphism for }j\leq k\},\\
\A_R^k(f)&=\{[g]\in[Y,Y]:gf\simeq f,\ \pi_j(g)\text{ is an isomorphism for }j\leq k\}.
\end{align*}
Here $[X,Y]$ denotes based homotopy classes. For $\varepsilon=L,R$ the inclusions $\A_\varepsilon^0(f)\supseteq\A_\varepsilon^1(f)\supseteq\A_\varepsilon^2(f)\supseteq\cdots$ define the relative homotopy filtration. Set
\[
\E_L(f)=\A_L^0(f)\cap\E(X),\qquad \E_R(f)=\A_R^0(f)\cap\E(Y).
\]
For $\varepsilon=L,R$ put
\[
N_\varepsilon(f)=\min\{k\ge0\mid \A_\varepsilon^k(f)=\E_\varepsilon(f)\},
\]
where the minimum of the empty set is infinity. Thus $N_L(f)$ is Yamaguchi's relative self-closeness number. And $N_R(f)$ is the Ren 's \emph{secondary relative self-closeness number} of $f$.

Consider a homotopy fibration $F\to E\xrightarrow{p}Y$ of simply connected spaces. The homotopy exact sequence gives $N_R(p)\le N(F)+1$. This bound is attained by fibrations of finite type. Can $N_R(p)$ be positive if all three spaces have finite CW homotopy type? The following rigidity theorem answers this question. Here finite type means that integral homology is finitely generated in each degree, whereas finite CW type means having the homotopy type of a finite CW complex.
\begin{theorem}[Primewise rigidity]\label{thm:prime}
Let $F\to E\xrightarrow{p}Y$ be a homotopy fibration of simply connected finite-type CW spaces.
\begin{enumerate}
\item Fix a prime $\ell$. If $\dim_{\F_\ell}H^*(F;\F_\ell)<\infty$ and $\dim_{\F_\ell}H^*(Y;\F_\ell)<\infty$, then every $g:Y\to Y$ satisfying $gp\simeq p$ is a mod-$\ell$ homology equivalence. Every fiber map induced by a choice of this homotopy, with middle map $\id_E$, is also a mod-$\ell$ homology equivalence.
\item If $F,Y$ have finite CW homotopy type, every such $g$ and every induced fiber map are homotopy equivalences. In particular,
\[
\NR(p)=0,\qquad \A_R^0(p)=\E_R(p).
\]
\end{enumerate}
\end{theorem}

The key step is to prove that if $p$ factors through the inclusion of a homotopy retract of $Y$, then this inclusion is a homology equivalence over the field in question. We compare the highest nonzero cohomological degrees in three fibrations. After $\ell$-completion we use the profinite monoid theory of Adams and Kuhn \cite{AK} to replace $g$ by a homotopy idempotent preserving the completed projection and having the same degrees of failure of invertibility in mod-$\ell$ cohomology. Splitting this idempotent gives the required factorization.

The reduction to homotopy idempotents also provides a way of computing the secondary relative number of a general map in rational homotopy theory. We first describe this number in terms of a minimal Sullivan model. Throughout the rational part, finite rational type means that the rational homology is finite-dimensional in each degree.

Let $f:X\to Y$ be a map between simply connected rational spaces of finite rational type, and write
\[
 \varphi:A=(\Lambda W,d)\longrightarrow B=(\Lambda V,d)
\]
for its minimal Sullivan model. For a connected nonnegatively graded CDGA $T$, write $T^+=\bigoplus_{n>0}T^n$ and $QT=T^+/(T^+)^2$. Denote the induced linear map of a CDGA morphism $\psi$ by $Q(\psi)$. For the minimal algebra $A$ we identify $QA$ with $W$. Set
\[
 S_R(\varphi)=\{[\psi]\in[A,A]\mid
                 \varphi\psi\simeq\varphi\},
\]
where brackets and $\simeq$ now refer to Sullivan homotopy. Let $\A_R^k(\varphi)$ consist of the classes in $S_R(\varphi)$ for which $Q^j(\psi)$ is invertible for $j\le k$, and let $\E_R(\varphi)$ consist of the classes represented by CDGA isomorphisms. The secondary relative number of $\varphi$ is
\[
 \NR(\varphi)=\min\{k\ge0:\A_R^k(\varphi)=\E_R(\varphi)\}.
\]
We retain the convention that the empty minimum is infinity.

\begin{theorem}[Sullivan model characterization]\label{thm:ratmodel}
Under the above hypotheses, the Sullivan correspondence identifies $\A_R^k(f)$ anti-isomorphically with $\A_R^k(\varphi)$ for every $k$ and identifies their subgroups of relative equivalences. In particular,
\[
 \NR(f)=\NR(\varphi).
\]
If $\psi$ is noninvertible, put $\nu(\psi)=\min\{n:Q^n(\psi)\text{ is not invertible}\}$. Then
\[
 \NR(f)=\sup_{\substack{\varphi\psi\simeq\varphi\\
                         \psi\text{ noninvertible}}}\nu(\psi).
\]
The supremum of an empty set of degrees is zero.
\end{theorem}

In view of Theorem~\ref{thm:ratmodel}, to determine
$N_R(f)$, we need to identify the possible values of
$\nu(\psi)$ for noninvertible endomorphisms $\psi$
satisfying $\varphi\psi\simeq\varphi$.
For this purpose, put $A_{<n}=\Lambda W^{<n}$ and define
\[
 \delta_n:W^n\to H^{n+1}(A_{<n}),\qquad w\mapsto[dw].
\]
By minimality and simple connectivity, $dw$ belongs to $A_{<n}$. Define the differential spaces and their upper degree by
\[
 D_R^n(\varphi)=\ker\delta_n\cap\ker Q^n(\varphi),
 \qquad \rho_R(\varphi)=\sup\{n:D_R^n(\varphi)\ne0\}.
\]

\begin{theorem}[Differential and Hurewicz bounds]\label{thm:ratdiff}
If $\varphi\psi\simeq\varphi$ and $n=\nu(\psi)$, then
\[
 0\ne\bigcup_{r\ge1}\ker((Q^n(\psi))^r)
          \subseteq D_R^n(\varphi).
\]
Writing $h_n:\pi_n(Y)\to H_n(Y;\Q)$ for the rational Hurewicz homomorphism, there is a natural isomorphism
\[
 D_R^n(\varphi)^*\cong
 \frac{\im h_n}{h_n(\im\pi_n(f))}.
\]
Consequently,
\[
 \NR(f)\le\rho_R(\varphi)=
 \sup\{n:h_n(\im\pi_n(f))\ne\im h_n\}.
\]
If $\NR(f)$ is positive and finite, it belongs to this set of degrees.
\end{theorem}
For example, if $h_n(\im\pi_n(f))=\im h_n$ in every degree $n$, then $\NR(f)=0$.

The differential spaces give a necessary condition for a degree to occur. To obtain an exact characterization, we use homotopy retracts. Let $\mathcal R_R(f)$ be the set of proper homotopy retracts
\[
 Z\xrightarrow{j}Y\xrightarrow{r}Z,\qquad rj\simeq\id_Z,
\]
such that $f$ factors through $j$ up to homotopy. Here proper means that $j$ is not a homotopy equivalence. For such a retract put $\mu(r)=\min\{n:\ker\pi_n(r)\ne0\}$.

\begin{theorem}[Idempotents and homotopy retracts]\label{thm:ratr}
Let $f$ and $\varphi$ be as in Theorem~\ref{thm:ratmodel}. For every noninvertible $\psi:A\to A$ satisfying $\varphi\psi\simeq\varphi$, there exists an idempotent CDGA endomorphism $e\ne\id_A$ with $\varphi e\simeq\varphi$ and
\begin{align*}
 \ker Q^n(e)&=\bigcup_{r\ge1}\ker((Q^n(\psi))^r),\\
 \im Q^n(e)&=\bigcap_{r\ge1}\im((Q^n(\psi))^r)
\end{align*}
for every $n$. In particular,
\[
 \NR(f)=\sup_{(Z,j,r)\in\mathcal R_R(f)}\mu(r).
\]
Every positive finite supremum is attained, and $\NR(f)=0$ if and only if $\mathcal R_R(f)$ is empty.
\end{theorem}

Idempotents in rational homotopy theory have been used to study product decompositions by Body and Douglas \cite{BD78,BD80}. In our setting the degreewise Fitting projection must retain the prescribed relative homotopy class. The proof uses finite Postnikov stages to construct a compatible homotopy, so no assumption of finite total rational homotopy dimension is made. Applying the retract formula together with the cohomological rigidity of factorizations used in Theorem~\ref{thm:prime}, we obtain the following consequence.

\begin{corollary}[Rational rigidity]\label{cor:ratrigid}
Let $F\to E\xrightarrow{p}Y$ be a homotopy fibration of simply connected rational spaces of finite rational type. If $H^*(F;\Q)$ and $H^*(Y;\Q)$ are finite-dimensional, then $\NR(p)=0$.
\end{corollary}

Returning to the integral setting, Theorem~\ref{thm:prime} rules out positive values of $\NR(p)$ in the finite CW case. For a general fibration, the connecting homomorphism singles out the part of $\pi_k(F)$ that determines whether the upper bound is attained.

\begin{theorem}[The critical degree of a fibration]\label{cor:critical}
Let $F\to E\xrightarrow{p}Y$ be a homotopy fibration of simply connected CW complexes with $2\le k=\N(F)<\infty$. Put
\[
 L=\pi_{k+1}(Y)/\im\pi_{k+1}(p)
 \cong\ker\bigl(\pi_k(F)\longrightarrow\pi_k(E)\bigr).
\]
Then $\NR(p)\le k+1$, with equality if and only if some $[g]\in\A_R^k(p)$ fails to induce an automorphism of $L$. In particular, if $\pi_k(F)\to\pi_k(E)$ is injective, then $\NR(p)\le k$.
\end{theorem}

The action on $L$ is well defined since $gp\simeq p$ implies that $g_*$ fixes $\im\pi_{k+1}(p)$ pointwise.

We now ask which intermediate values can occur for a fixed $\N(F)$. The following theorem gives the complete list in both categories.

\begin{theorem}[Realization in fibrations]\label{thm:fib-realization}
The pairs $(\N(F),\NR(p))$ with finite entries realized by homotopy fibrations $F\to E\xrightarrow{p}Y$ are precisely the following:
\begin{enumerate}
\item for simply connected spaces of finite CW type,
\[
\{(0,0)\}\cup\{(a,0):a\geq2\};
\]
\item for simply connected CW complexes of finite type,
\[
\{(0,0)\}\cup\{(a,b):a\geq2,\ b=0\text{ or }3\leq b\leq a+1\}.
\]
\end{enumerate}
Every pair in either set admits a non-nullhomotopic projection \(p\). The second classification also holds in the simply connected rational finite-type category.
\end{theorem}

Our realizations of positive values use products of fibrations. The following theorem explains how a factor with a section affects the secondary relative number.
\begin{theorem}[Products and pairings]\label{prop:pairing}
Let $f_i:X_i\to Y_i$ be maps of simply connected CW complexes. For $f=f_1\times f_2$, or for $f=\langle f_1,f_2\rangle$ when $X_1=X_2$, one has
\[
 \max\{\NR(f_1),\NR(f_2)\}\le\NR(f)\le\N(Y_1\times Y_2).
\]
If $f_1$ has a right homotopy inverse, then $\NR(f_1\times f_2)=\NR(f_2)$.
For pairings the lower bound can differ from $\NR(f)$ by an arbitrarily large amount, even when both components are identities.
\end{theorem}

To realize $3\le b\le a+1$ we take the product of a projection with fiber $K(\Z,a)$ and the path fibration over $K(\Z,b)$. The projection has a section and the path space is contractible, so the product has secondary relative number $b$. The fiber has absolute number $a$ since $b-1\le a$. Example~\ref{ex:model} describes the corresponding rational construction.
For the last assertion, the diagonal $\Delta:S^n\to S^n\times S^n$ has $\NR(\Delta)=n$ for every $n\ge2$.

We next consider the realization problem for cofibration sequences \(B\xrightarrow{i}X\xrightarrow{q}C\). In this setting, neither \(N_L(q)\) nor \(N_R(q)\) is bounded above in terms of \(N(B)\) alone, even when all three spaces are simply connected finite CW complexes. In fact, for any fixed value \(N(B)\geq 2\), the two relative self-closeness numbers of \(q\) can be prescribed independently, subject only to the restrictions in the following theorem.

\begin{theorem}[Simultaneous realization]\label{thm:joint}
A triple of nonnegative integers $(a,b,c)=(\N(B),\NL(q),\NR(q))$ occurs for a cofibration sequence $B\xrightarrow{i}X\xrightarrow{q}C$ of simply connected finite CW complexes if and only if it is $(0,0,0)$ or
\[
a\geq2,\qquad b\in\{0\}\cup\Z_{\geq2},\qquad c\in\{0\}\cup\Z_{\geq3}.
\]
Every admissible triple admits a realization with $q$ non-nullhomotopic.
\end{theorem}

Theorem~\ref{thm:joint} leaves open which invariant of the initial space can bound $\NR(q)$. Passing from $B$ to its suspension gives such a bound.
\begin{theorem}[Cofibration bounds]\label{prop:cof-right}
For a cofibration sequence $B\xrightarrow{i}X\xrightarrow{q}C$ of simply connected finite-type CW complexes,
\[
\NR(i)\leq\N(C),\qquad \NR(q)\leq\N(\Sigma B).
\]

\end{theorem}
We determine all possible pairs for the first inequality.

\begin{theorem}[Realization for the inclusion]\label{thm:cof-realization}
For cofibration sequences $B\xrightarrow{i}X\xrightarrow{q}C$ of simply connected finite CW complexes the possible pairs $(N(C),N_R(i))$ form the set
\[
\{(0,0)\}\cup\{(a,b):a\ge2,\ b=0\text{ or }2\le b\le a\}.
\]
Every pair admits a realization with $i$ non-nullhomotopic.
\end{theorem}

Section~2 treats basic properties, pairings and products. Section~3 proves primewise rigidity. Section~\ref{sec:rational} establishes the Sullivan model characterization, the Hurewicz bound and the rational retract formula. Section~5 treats bounds and realization in fibrations. Section~6 considers the inclusion in a cofibration sequence, and Section~\ref{sec:joint} proves the simultaneous realization theorem.

\section{Basic properties and product maps}

All spaces and maps are pointed, and all homotopies preserve basepoints. Unless otherwise stated, all spaces are simply connected CW complexes or have that homotopy type. Finite type means that the integral homology groups are finitely generated in each degree, equivalently in this setting that a finite-type CW model exists. Finite CW type means homotopy equivalent to a finite CW complex. All homology groups without specified coefficients are integral. For a homotopy cofibration we freely replace its first map by a cellular mapping cylinder inclusion; this does not change the invariants.

\begin{lemma}\label{prop:comparison}
For a self-map of a simply connected CW complex of finite type, inducing isomorphisms through degree $k$ on homotopy is equivalent to doing so on integral homology.
\end{lemma}
\begin{proof}
The forward implication follows by passage to the $k$th Postnikov section. For the converse, relative Hurewicz applied to the mapping cylinder gives isomorphisms below $k$ and a surjection in degree $k$ on homotopy. For $k\ge2$ the latter is an isomorphism since the homotopy group is finitely generated abelian by Serre's finiteness theorem. The cases $k=0,1$ are automatic. See also \cite[Corollary~42]{OY20}.
\end{proof}
The numbers are homotopy invariants of the arrow, and
\[
0\leq\NL(f)\leq\N(X),\qquad
0\leq\NR(f)\leq\N(Y).
\]
A left homotopy inverse of $f$ forces $\NL(f)=0$, a right homotopy inverse forces $\NR(f)=0$, and a nullhomotopic $f$ gives the absolute numbers of its domain and target, respectively. If $f_2\simeq h f_1$ for maps with common domain, then $\NL(f_1)\leq\NL(f_2)$; if $f_1\simeq f_2h$ for maps with common target, then $\NR(f_2)\leq\NR(f_1)$. These assertions follow by inclusion of the stabilizers. The number one cannot occur in either relative filtration, and $\N(T)=0$ if and only if $T$ is contractible. For any $n\geq2$, $\N(S^n)=n$, and a wedge of finitely many simply connected spheres has absolute number equal to its largest sphere dimension.

For a product projection $p:X\times Y\to Y$, the equality $\NL(p)=\N(X)$ was established by Choi \cite[Theorem~3.2]{Choi26}; $\NR(p)=0$ follows from the section.

A map into a product can impose a weaker restriction on self-maps of the product than its components impose on the individual factors. We first compare the corresponding numbers.

\begin{proof}[Proof of Theorem~\ref{prop:pairing}]

A self-map of $Y_i$ preserving $f_i$ extends by the identity on the other factor to a self-map preserving $f$. This extension induces isomorphisms on homotopy groups through exactly the same degrees as the original map. It is an equivalence precisely when the original map is one. This proves the lower bound in both cases. The upper bound follows from the definition.

For the last assertion let $s:Y_1\to X_1$ satisfy $f_1s\simeq\id_{Y_1}$. Write $j_i$ and $p_i$ for the factor inclusions and projections of $Y_1\times Y_2$. If $g(f_1\times f_2)\simeq f_1\times f_2$, precomposition with $(s,*)$ gives $gj_1\simeq j_1$. Restriction to $X_2$ gives $vf_2\simeq f_2$ for $v=p_2gj_2$. Thus in every degree $t\geq2$,
\[
 \pi_t(g)=\begin{pmatrix}1&*\\0&\pi_t(v)\end{pmatrix}.
\]
If $\NR(f_2)=k<\infty$ and $g$ induces isomorphisms through degree $k$, so does $v$. Hence $v$ is an equivalence, and the matrix shows that $g$ is an equivalence. The lower bound covers the infinite case.
Example~\ref{ex:diagonal} below proves the last assertion.
\end{proof}

\begin{corollary}\label{cor:factorinclusion}
For the inclusion $j_1:Y_1\to Y_1\times Y_2$ one has $\NR(j_1)=\N(Y_2)$.
\end{corollary}
\begin{proof}
Apply Theorem~\ref{prop:pairing} to $\id_{Y_1}$ and the basepoint inclusion $*\to Y_2$.
\end{proof}

\begin{example}\label{ex:diagonal}
For pairings the lower bound can be strict even when both components are identities. Let $\Delta:S^n\to S^n\times S^n$ be the diagonal, $n\geq2$.
The map $\Delta p_1$ fixes $\Delta$ and has rank one on $H_n$. It induces isomorphisms below degree $n$. Conversely, an isomorphism on $\pi_n$ induces an isomorphism on $H_n$ by Hurewicz. The induced ring map is therefore surjective since the integral cohomology ring is generated in degree $n$. Each group is free of finite rank, so this is a cohomology isomorphism and hence a homotopy equivalence by duality of free groups and the homological Whitehead theorem. Hence
\[
 \NR(\Delta)=n,\qquad \NR(\id_{S^n}\times\id_{S^n})=0.
\]
Thus even when the two component numbers vanish, the number of the pairing can be arbitrarily large.
\end{example}

\section{Rigidity of finite fibrations}
For a field $K$ and a connected space $T$ of finite-dimensional $K$-cohomology, write
\[
\hd_K(T)=\max\{j\geq0:H^j(T;K)\neq0\}.
\]
\begin{lemma}[Additivity of top cohomological degree]\label{lem:hd}
Suppose $U\to V\to T$ is a homotopy fibration with simply connected base, connected fiber and finite-dimensional $K$-cohomology of $U$ and $T$. Then $H^*(V;K)$ is finite-dimensional and
\[\hd_K(V)=\hd_K(U)+\hd_K(T).\]
\end{lemma}
\begin{proof}
Set $m=\hd_K(U)$ and $n=\hd_K(T)$. The cohomological Serre spectral sequence has
\[E_2^{s,t}=H^s(T;K)\otimes_K H^t(U;K)\Longrightarrow H^{s+t}(V;K).\]
It vanishes outside the rectangle $0\leq s\leq n$, $0\leq t\leq m$. The nonzero term $E_2^{n,m}$ cannot support or receive a differential: an outgoing differential has first coordinate larger than $n$, and an incoming differential has second coordinate larger than $m$. Consequently $E_\infty^{n,m}\neq0$. The first-quadrant spectral sequence converges with a finite filtration in each total degree; the rectangle also bounds the total dimension. This proves the assertion.
\end{proof}

\begin{proposition}[Rigidity of factorizations through homotopy retracts]\label{thm:retract}
Let $F\to E\xrightarrow{p}Y$ be a homotopy fibration of simply connected spaces. Assume that $H^*(F;K)$ and $H^*(Y;K)$ are finite-dimensional over a field $K$. Suppose that there are maps $j:Z\to Y$, $r:Y\to Z$ and $h:E\to Z$ such that
\[rj\simeq\id_Z,\qquad jh\simeq p.\]
Then $j$ is a $K$-homology equivalence.
\end{proposition}
\begin{proof}
We may work with the connected component of $Z$ containing its basepoint. It is simply connected because $rj\simeq\id_Z$. Let $L=\hofib(j)$ and $D=\hofib(r)$. Both are connected; in particular $D$ is simply connected since $r$ is split surjective on all homotopy groups. The map
\[
\Omega D\longrightarrow\Omega Y\longrightarrow L
\]
is an equivalence. Indeed, in every positive degree the long exact sequences for $j$ and $r$, together with $r_*j_*=\id$, identify its induced homomorphism with the isomorphism
\[
\ker(\pi_{s+1}(r))\xrightarrow{\cong}
\pi_{s+1}(Y)/\im\pi_{s+1}(j)\qquad(s\geq1).
\]
Connectedness and Whitehead's theorem finish the verification.

The homotopy $jh\simeq p$ induces a map $\alpha:F\to L$ between the homotopy fibers over the basepoint of $Y$. Naturality gives the homotopy commutative diagram
\[
\begin{array}{ccccc}
\Omega Y&\longrightarrow&F&\longrightarrow&E\\
\Vert&&\downarrow\alpha&&\downarrow h\\
\Omega Y&\longrightarrow&L&\longrightarrow&Z.
\end{array}
\]
Thus the composite $\Omega D\to\Omega Y\to F\xrightarrow{\alpha}L$ is an equivalence. Its inverse, followed by $\Omega D\to F$, gives a right homotopy inverse of $\alpha$. Hence $L$ is a homotopy retract of $F$, and $H^*(L;K)$ is finite-dimensional.

Consider the homotopy pullback $E'=E\times_Y^h Z$:
\[
\begin{array}{ccc}
E'&\longrightarrow&E\\
\downarrow&&\downarrow p\\
Z&\xrightarrow{j}&Y.
\end{array}
\]
There are two homotopy fibrations $F\to E'\to Z$ and $L\to E'\to E$. The bases are simply connected. Since $Z$ is a retract of $Y$, its cohomology is finite-dimensional and $\hd_K(Z)\leq\hd_K(Y)$. Applying Lemma~\ref{lem:hd} three times gives
\begin{align*}
\hd_K(E')&=\hd_K(F)+\hd_K(Z),\\
\hd_K(E')&=\hd_K(L)+\hd_K(E),\\
\hd_K(E)&=\hd_K(F)+\hd_K(Y).
\end{align*}
Consequently
\[\hd_K(Z)=\hd_K(Y)+\hd_K(L).\]
The inequality $\hd_K(Z)\leq\hd_K(Y)$ forces $\hd_K(L)=0$. As $L$ is connected, it is $K$-acyclic in positive degrees. The Serre spectral sequence of $L\to Z\xrightarrow{j}Y$ now gives that $j^*$ is an isomorphism. Over a field this implies that $j$ is a homology equivalence with coefficients in $K$.
\end{proof}

\begin{corollary}\label{cor:idem}
Under the hypotheses of Proposition~\ref{thm:retract}, every homotopy idempotent $e:Y\to Y$ satisfying $ep\simeq p$ is a $K$-homology equivalence.
\end{corollary}
\begin{proof}
A pointed homotopy idempotent splits in the homotopy category of CW complexes (for example, by its mapping telescope; see also \cite{AK}). Write $e\simeq jr$ with $rj\simeq\id_Z$. Then $p\simeq jrp$; Proposition~\ref{thm:retract} applies. Both $j$ and $r$ are $K$-homology equivalences and hence so is $e$.
\end{proof}

\medskip
We now use rigidity of factorizations through homotopy retracts to study arbitrary self-maps preserving the projection. Fix a prime $\ell$ and denote Bousfield--Kan $\ell$-completion by $T^\wedge_\ell$. We use two standard facts about completion of simply connected finite-type spaces \cite{BK,Sul,AK}: completion preserves mod-$\ell$ homology and preserves a fibration with simply connected base; moreover the pointed homotopy classes of maps into the completion have the Sullivan profinite topology described by finite $\ell$-Postnikov targets. In particular the endomorphism monoid of a completed finite-type space is profinite (Adams--Kuhn \cite[Propositions 2.1 and 2.4, Section 3]{AK}). Precomposition is continuous for this topology, and the actions on finite mod-$\ell$ cohomology groups are continuous. To recall the latter two properties, the topology is detected by postcomposition with maps to spaces having finitely many nonzero homotopy groups, each a finite $\ell$-group. Precomposition commutes with these tests; the cohomology tests are obtained by taking the target $K(\F_\ell,j)$. The inverse-limit description of maps into a completion also shows that equality of all these finite-target tests detects equality of homotopy classes. For a source obtained by completing a finite-type nilpotent space one can equivalently use its uncompleted source, by the mapping property of completion.

\begin{lemma}[Relative idempotent reduction]\label{lem:completion}
Let $X,Y$ be simply connected finite-type CW complexes and $f:X\to Y$. Write $\bar f:X^\wedge_\ell\to Y^\wedge_\ell$ for its completion. If $g:Y^\wedge_\ell\to Y^\wedge_\ell$ satisfies $g\bar f\simeq\bar f$, there exists a homotopy idempotent $e$ in the closure of the positive powers of $[g]$ such that $e\bar f\simeq\bar f$. Furthermore, for every degree $j$,
\[
H^j(e;\F_\ell)\text{ is invertible}\quad\Longleftrightarrow\quad
H^j(g;\F_\ell)\text{ is invertible}.
\]
\end{lemma}
\begin{proof}
Put $M=[Y^\wedge_\ell,Y^\wedge_\ell]$ and let $S=\overline{\{[g]^n:n\geq1\}}$. In every finite quotient of $M$, some positive power of $[g]$ is idempotent. More explicitly, the sequence of powers in a finite monoid is eventually periodic, and any sufficiently large multiple of its period gives an idempotent power. For a finite family of quotients one can take a common refinement. The closed subsets of $S$ on which the corresponding quotient images are idempotent therefore have the finite intersection property. Compactness of $M$ gives $[e]\in S$ whose image is idempotent in every finite quotient. Thus $e^2\simeq e$. This is the standard profinite argument in \cite[Section 3]{AK}.

Since $[g]^n[\bar f]=[\bar f]$ for every positive integer $n$, continuity of precomposition and the Hausdorff mapping topology give $e\bar f\simeq\bar f$. In any degree $j$, the cohomology action takes values in the finite discrete monoid $\operatorname{End}_{\F_\ell}(H^j(Y^\wedge_\ell;\F_\ell))$. Hence $H^j(e;\F_\ell)$ is a positive power of $H^j(g;\F_\ell)$. A power of a finite-dimensional linear endomorphism is invertible precisely when the endomorphism is invertible. This proves the assertion.
\end{proof}

\begin{proof}[Proof of Theorem~\ref{thm:prime}(1)]

By the Bousfield--Kan fiber lemma \cite{BK}, there is a homotopy fibration
\[F^\wedge_\ell\longrightarrow E^\wedge_\ell\xrightarrow{\bar p}Y^\wedge_\ell.\]
The spaces remain simply connected, and completion preserves their mod-$\ell$ homology. Suppose that $g$ fails to be a mod-$\ell$ homology equivalence. Then its completion $\bar g$ also fails to be one and satisfies $\bar g\bar p\simeq\bar p$.

Lemma~\ref{lem:completion} produces a homotopy idempotent $e:Y^\wedge_\ell\to Y^\wedge_\ell$ which is not a mod-$\ell$ homology equivalence but satisfies $e\bar p\simeq\bar p$. On the other hand, Corollary~\ref{cor:idem} applied to the completed fibration over $K=\F_\ell$ shows that $e$ is a mod-$\ell$ homology equivalence. This contradiction proves that $g$ is a mod-$\ell$ homology equivalence.

Choose a homotopy $gp\simeq p$ and let $u:F\to F$ be the resulting fiber map. Completion gives a morphism of homotopy fibrations with middle map $\id_{E^\wedge_\ell}$ and base map $\bar g$. The latter is a homotopy equivalence by the mod-$\ell$ Whitehead theorem for simply connected $\ell$-complete nilpotent spaces \cite{BK}. The long exact homotopy sequences imply that $u^\wedge_\ell$ is a weak equivalence and hence a homotopy equivalence. Since completion preserves mod-$\ell$ homology, $u$ is a mod-$\ell$ homology equivalence as well.

\end{proof}

\begin{corollary}\label{cor:allprimes}
If the cohomological finiteness hypothesis of Theorem~\ref{thm:prime}(1) holds for every prime $\ell$, every $g$ preserving $p$ is a homotopy equivalence. Hence $\NR(p)=0$.
\end{corollary}
\begin{proof}
The groups $\widetilde H_j(C_g;\Z)$ of the mapping cone of $g$ are finitely generated. Theorem~\ref{thm:prime}(1) gives $\widetilde H_j(C_g;\F_\ell)=0$ for every prime $\ell$ and every $j$. The universal coefficient theorem implies $\widetilde H_j(C_g;\Z)\otimes\F_\ell=0$ for all primes. A finitely generated abelian group with this property is zero. Thus $g$ is an integral homology equivalence and hence a homotopy equivalence.
\end{proof}

\begin{proof}[Proof of Theorem~\ref{thm:prime}(2)]
Finite CW type satisfies the cohomological finiteness hypothesis for all primes. The corollary applies, and the long exact homotopy sequences of the fibration imply that every induced fiber map, with middle map homotopic to the identity, is an equivalence as well.
\end{proof}

In particular, the stabilizer $\{[g]\in[Y,Y]:gp\simeq p\}$ of the projection is a group. Indeed it is closed under composition, and the inverse of any equivalence preserving $p$ also preserves $p$. Notice that the theorem is not asserting that $g\simeq\id_Y$: the quaternionic and octonionic Hopf fibrations and the fibrations $SU(n-1)\to SU(n)\to S^{2n-1}$, $n\geq3$, illustrate that no section hypothesis is necessary.

\section{Sullivan models and rational retracts}\label{sec:rational}

We now work with simply connected rational CW spaces of finite rational type. All CDGAs in this section are over $\Q$, and all morphisms preserve the unit. Let $\varphi:A=(\Lambda W,d)\to B=(\Lambda V,d)$ be as in the introduction. For a minimal Sullivan algebra, homotopic morphisms induce the same linear maps on indecomposables. A CDGA endomorphism is an isomorphism precisely when its linear part is invertible in every degree. Indeed, the decomposable part of an element of degree $n$ belongs to the subalgebra generated below degree $n$. Induction on degree gives an inverse as a graded algebra map, and the inverse commutes with the differential.

\begin{proof}[Proof of Theorem~\ref{thm:ratmodel}]
By the contravariant Sullivan correspondence \cite{FHT}, a self-map $g:Y\to Y$ with model $\psi$ satisfies $gf\simeq f$ precisely when $\varphi\psi\simeq\varphi$. The identification
\[
 W^n\cong\operatorname{Hom}_{\Q}(\pi_n(Y),\Q)
\]
takes $Q^n(\psi)$ to the dual of $\pi_n(g)$. Thus the relative filtrations correspond with composition reversed, and the isomorphisms of minimal algebras correspond to the homotopy equivalences. The definitions give $\NR(f)=\NR(\varphi)$. An endomorphism $\psi$ failing to be an isomorphism lies in the relative filtration through degree $\nu(\psi)-1$ and in no higher stage. Taking the supremum of these first degrees proves the last equality, including the empty and unbounded cases.
\end{proof}

\begin{proof}[Proof of Theorem~\ref{thm:ratdiff}]
We first note that $K^n=\ker\delta_n$ has an intrinsic description. It is the image of the natural map $H^n(A)\to (QA)^n$. In fact, if $[dw]=0$ in $H^{n+1}(A_{<n})$, then $dw=d\xi$ for some $\xi\in A_{<n}^n$, and $w-\xi$ is a cocycle with linear part $w$. Conversely, a cocycle with linear part $w$ is of the form $w+\eta$, with $\eta\in A_{<n}^n$, so $dw=-d\eta$. Minimality ensures that boundaries have zero linear part.

Suppose $\varphi\psi\simeq\varphi$ and $n=\nu(\psi)$. The restriction $\psi_{<n}$ to $A_{<n}$ is an isomorphism. For a generator $w\in W^n$, write $\psi(w)=Q^n(\psi)(w)+\xi_w$ with $\xi_w\in A_{<n}^n$. Comparing differentials gives the commutative diagram
\[
\begin{array}{ccc}
 W^n&\xrightarrow{\delta_n}&H^{n+1}(A_{<n})\\
 \downarrow\scriptstyle Q^n(\psi)&&
 \downarrow\scriptstyle H^{n+1}(\psi_{<n})\\
 W^n&\xrightarrow{\delta_n}&H^{n+1}(A_{<n}).
\end{array}
\]
If $(Q^n(\psi))^r(w)=0$ for some $r\ge1$, then
$(H^{n+1}(\psi_{<n}))^r\delta_n(w)=0$. Since the latter endomorphism is invertible, $\delta_n(w)=0$. The relative homotopy also gives
\[
 Q^n(\varphi)(Q^n(\psi))^r=Q^n(\varphi),
\]
so $Q^n(\varphi)(w)=0$. Finite dimensionality of $W^n$ and failure of invertibility in degree $n$ give the asserted nonzero subspace of $D_R^n(\varphi)$.

For the topological interpretation set $P=\pi_n(Y)$, $J=\ker h_n$ and $I=\im\pi_n(f)$. The map $H^n(A)\to (QA)^n$ is dual to $h_n$ \cite{FHT}. With respect to the natural pairing between $W^n$ and $P$, this gives $K^n=J^\perp$ and $\ker Q^n(\varphi)=I^\perp$. Consequently
\[
 D_R^n(\varphi)=(J+I)^\perp,\qquad
 (D_R^n(\varphi))^*\cong P/(J+I)
   \cong\im h_n/h_n(I).
\]
These identifications are induced by the natural pairings and the Hurewicz homomorphism. The upper bound follows from Theorem~\ref{thm:ratmodel} and the nonzero subspace just constructed. A positive finite supremum of first singular degrees is attained, proving the last assertion.
\end{proof}

\begin{corollary}\label{cor:ratlinear}
If $d=0$ on $A,B$ and $\varphi(W)\subseteq V$, then
\[
 \NR(\varphi)=\sup\{n:\ker Q^n(\varphi)\ne0\}.
\]
If $A=A_0\otimes(\Lambda U,0)$, with $U\ne0$ concentrated in degree $m$, and $\varphi$ is homotopic to a morphism vanishing on $U$, then
\[
 m\le\NR(\varphi)\le\rho_R(\varphi).
\]
In particular, the upper bound is attained whenever $m=\rho_R(\varphi)$.
\end{corollary}
\begin{proof}
For the first assertion, $\ker\delta_n=W^n$ for each $n$. For every degree with nonzero kernel choose a complement to $\ker Q^n(\varphi)$ in $W^n$. The projection onto this complement, extended by the identity in the other degrees, defines an endomorphism preserving $\varphi$ with first singular degree $n$. For the second assertion, the endomorphism fixing $A_0$ and killing $U$ has first singular degree $m$. It preserves $\varphi$ up to homotopy, by the assumption on the representative of $\varphi$. The inequalities follow from the preceding two theorems.
\end{proof}

We now turn to an exact formula using idempotents. The following elementary construction applies to the graded pieces of the full CDGA, not only to indecomposables.

\begin{lemma}\label{lem:ratfitting}
Let $T$ be a connected degreewise finite-dimensional CDGA and let $\psi:T\to T$ be an endomorphism. In each degree put
\[
 T_{\rm inv}^n=\bigcap_{r\ge1}\im(\psi^r|_{T^n}),\qquad
 T_{\rm nil}^n=\bigcup_{r\ge1}\ker(\psi^r|_{T^n}).
\]
Then $T=T_{\rm inv}\oplus T_{\rm nil}$ as graded vector spaces, where $T_{\rm inv}$ is a unital differential subalgebra and $T_{\rm nil}$ is a differential ideal. The projection $e$ onto $T_{\rm inv}$ along $T_{\rm nil}$ is an idempotent CDGA endomorphism, and $Q^n(e)$ is the Fitting projection of $Q^n(\psi)$.
\end{lemma}
\begin{proof}
The stable images and stable kernels give the ordinary Fitting decomposition in each finite-dimensional degree. If homogeneous $a,b$ lie in the stable image, for every $r$ we can write $a=\psi^r(a_r)$ and $b=\psi^r(b_r)$. Hence $ab=\psi^r(a_rb_r)$ also lies there. The differential and the unit preserve this subalgebra. If $\psi^r(a)=0$, then $\psi^r(ab)=0$ for all $b$ and $\psi^r(da)=0$. Thus the stable kernel is a differential ideal, so the projection is a CDGA morphism. The quotient $T^n\to(QT)^n$ is equivariant and sends the stable image and stable kernel into the corresponding summands of the induced linear map. Uniqueness of the Fitting decomposition implies that the projection induces the asserted projection on indecomposables.
\end{proof}

The following finite-stage homotopy detection is needed because no common exponent need stabilize all generator degrees simultaneously.

\begin{lemma}\label{lem:ratstages}
Let $A=(\Lambda W,d)$ and $B$ be simply connected minimal Sullivan algebras of finite type over $\Q$. Two morphisms $A\to B$ are Sullivan homotopic if their restrictions to $A_{\le n}=\Lambda W^{\le n}$ are homotopic for every $n$.
\end{lemma}
\begin{proof}
Let $X,Y$ be the rational spaces modeled by $B,A$. The inclusions $A_{\le n}\to A$ model the projections $Y\to Y_n$ of the Postnikov tower. Choose a tower of fibrations whose inverse limit models $Y$, and use the induced tower of pointed mapping complexes $M_n=\operatorname{Map}_*(X,Y_n)$, based at the projections of the first map. Its homotopy limit models the mapping space into $Y$ \cite{BK}. We show that for fixed $n$ the images of $\pi_1(M_m)$ in $\pi_1(M_n)$ stabilize as $m$ increases.

The Postnikov extension over $Y_{j-1}$ is principal since $Y$ is simply connected. Thus $M_j$ is modeled by the homotopy fiber of the map induced by the $k$-invariant from $M_{j-1}$ to
\[
 L_j=\operatorname{Map}_*(X,K(\pi_j(Y),j+1)).
\]
We use the path specified by the chosen lift to base this homotopy fiber. The target is a simplicial abelian group model whose positive homotopy groups are finite-dimensional rational vector spaces, by the description in terms of cohomology of $X$. Induction using the homotopy exact sequence gives the same property for $\pi_t(M_j)$, $t\ge2$: the relevant groups are extensions of kernels by cokernels of homomorphisms of finite-dimensional rational vector spaces. Such extensions are again finite-dimensional rational vector spaces as abelian groups.

For degree one, writing $G_j=\pi_1(M_j)$, we have a central extension
\[
 1\to\operatorname{coker}(\pi_2(M_{j-1})\to\pi_2(L_j))
 \to G_j\to\ker(G_{j-1}\to\pi_1(L_j))\to1 .
\]
Centrality follows from the principal loop-space action on the homotopy fiber: monodromy on $\pi_1(\Omega L_j)$ is trivial since $L_j$ is a simplicial abelian group model. Inductively $G_j$ is uniquely divisible and admits a finite central series with finite-dimensional rational vector spaces as factors. To verify the induction, a central extension of uniquely divisible groups is uniquely divisible, since a root in the quotient can be lifted and corrected by the unique root in the central kernel. The kernel of a homomorphism to a rational vector space is closed under roots. Intersecting the central series of $G_{j-1}$ with this kernel gives uniquely divisible subgroups and rational subspaces in each successive factor.

Now the images of $G_m$ in $G_n$ are divisible subgroups forming a descending chain. Their intersections with a fixed central series of $G_n$ are divisible, by uniqueness of roots in $G_n$. The resulting images in every successive rational vector space stabilize by finite dimensionality. Nested subgroups with the same images in every successive factor coincide, as one sees inductively along the central series. This proves the desired stabilization.

At each stage the endpoint-preserving homotopy classes of paths between the two projected maps form a nonempty torsor under $G_n$. The images of higher path-class sets are nested cosets of the image subgroups and hence stabilize. These stable image sets map onto one another, by taking representatives at a sufficiently high common stage. Choose compatible classes. The fibration property of the mapping-space tower allows representatives to be adjusted relative to the endpoints so that the paths project exactly to one another. Their limit gives a homotopy into $Y$. The Sullivan correspondence gives the required Sullivan homotopy.
\end{proof}

\begin{proof}[Proof of Theorem~\ref{thm:ratr}]
Apply Lemma~\ref{lem:ratfitting} to $A$ and $\psi$. Its projection $e$ has the stated stable image and stable kernel on indecomposables. In particular, failure of invertibility occurs in the same degrees for $e$ and $\psi$, and $e\ne\id_A$.

It remains to verify $\varphi e\simeq\varphi$. Fix $n$ and write $i_n:A_{\le n}\to A$ for inclusion. Since $W^{\le n}$ is finite-dimensional, there is an exponent $r$ such that $\psi^r(w-e(w))=0$ for a basis of $W^{\le n}$. Thus $\psi^r e i_n=\psi^r i_n$. The given relative homotopy implies $\varphi\psi^r\simeq\varphi$, and consequently
\[
 \varphi e i_n\simeq\varphi\psi^r e i_n
       =\varphi\psi^r i_n\simeq\varphi i_n.
\]
Lemma~\ref{lem:ratstages} gives the desired homotopy on $A$. If $\dim W<\infty$, the exponent can be chosen at once on all generators, so finite-stage detection is unnecessary in that case.

For any proper homotopy retract $(Z,j,r)\in\mathcal R_R(f)$, the self-map $jr$ satisfies $jrf\simeq f$, and it is not an equivalence. Since $rj\simeq\id_Z$, the map $\pi_n(jr)$ is a projection with kernel $\ker\pi_n(r)$. Thus $\mu(r)$ is its first singular degree and Theorem~\ref{thm:ratmodel} gives $\mu(r)\le\NR(f)$.

Conversely let $\psi$ represent any noninvertible relative self-map. The idempotent just obtained splits strictly through its image CDGA,
\[
 A\xrightarrow{a}R\xrightarrow{b}A,\qquad
 R=e(A),\quad ab=\id_R,\quad ba=e .
\]
Here $a$ is the projection onto $R$ and $b$ is the inclusion. The algebra $R$ is connected, simply connected and degreewise finite-dimensional. Taking its minimal model and using Sullivan correspondence produces a simply connected rational space $Z$ of finite rational type and a homotopy retract $Z\xrightarrow{j}Y\xrightarrow{r}Z$. Its composite $jr$ is modeled by $e$ and satisfies $jrf\simeq f$. This gives the factorization through $j$. The retract is proper since $e$ is noninvertible, and $\mu(r)=\nu(e)=\nu(\psi)$. Taking suprema proves the formula. A nonempty bounded set of positive integer degrees has a maximum. Since a proper retract necessarily has $\mu(r)>0$, the vanishing criterion follows.
\end{proof}

There is also a version of the exact formula in terms of the differential spaces in Theorem~\ref{thm:ratdiff}. Define
\[
 D_{\rm eff}^n(\varphi)=
 \sum_{\substack{e^2=e,\ \varphi e\simeq\varphi\\
                  e\ne\id_A,\ \nu(e)=n}}\ker Q^n(e).
\]
Every summand belongs to $D_R^n(\varphi)$. Theorem~\ref{thm:ratr} gives
\[
 \NR(f)=\sup\{n:D_{\rm eff}^n(\varphi)\ne0\}.
\]
In particular, if $0<\rho_R(\varphi)<\infty$, the differential upper bound is attained exactly when $D_{\rm eff}^{\rho_R(\varphi)}(\varphi)\ne0$.

\begin{proof}[Proof of Corollary~\ref{cor:ratrigid}]
If $p$ factors through a homotopy retract $Z\xrightarrow{j}Y$, Proposition~\ref{thm:retract}, applied over $\Q$, implies that $j$ is a rational homology equivalence. Since $Y$ and its homotopy retract $Z$ are simply connected rational spaces, this makes $j$ a homotopy equivalence. Thus no proper retract through which $p$ factors exists, and Theorem~\ref{thm:ratr} gives $\NR(p)=0$.
\end{proof}

\section{Bounds and realization in fibrations}

We give the general estimate and identify the single critical degree for the target-relative number. For context, we also record the source-relative comparison with the fiber; the source-relative fibration problem was already considered in \cite{Y}.

\begin{proposition}\label{prop:fib-bound}
Let $F\to E\xrightarrow{p}Y$ be a homotopy fibration of simply connected CW spaces and suppose $k=\N(F)<\infty$. Then
\[
\NL(p)\leq k,\qquad \NR(p)\leq k+1.
\]
Moreover, $\NR(p)$ cannot equal one or two. If $k=0$, both relative numbers are zero.
\end{proposition}
\begin{proof}
For a self-map $h:E\to E$ satisfying $ph\simeq p$, choose the induced fiber map $u$ with base map $\id_Y$. In the natural exact sequences
\begin{equation}\label{eq:fiber-short}
0\longrightarrow \pi_{j+1}(Y)/\im\pi_{j+1}(p)
\longrightarrow\pi_j(F)\longrightarrow\ker\pi_j(p)\longrightarrow0
\qquad (j\geq2),
\end{equation}
the left term is fixed. If $h$ induces isomorphisms through degree $k$, its action on the right term is invertible in these degrees: $p_*h_*=p_*$, so both the automorphism and its inverse preserve the kernel. The short five lemma makes $u$ invertible through degree $k$, hence an equivalence. The long exact sequence makes $h$ an equivalence. This proves the first inequality.

For a self-map $g:Y\to Y$ satisfying $gp\simeq p$, choose the induced fiber map $u$ with middle map $\id_E$. In \eqref{eq:fiber-short} the right term is fixed. If $g$ induces isomorphisms through degree $k+1$, its induced homomorphism on the left term is invertible for $j\leq k$, since it fixes $\im\pi_{j+1}(p)$ pointwise. Hence $u$ is an equivalence, and so is $g$ by the long exact sequence. Finally, simple connectivity of $F$ implies surjectivity of $\pi_2(p)$; thus every $g$ preserving $p$ fixes $\pi_2(Y)$. The zeroth, first and second target-relative stages coincide. If $k=0$, $F$ is contractible, $p$ is an equivalence, and both numbers are zero.
\end{proof}

At $j=k$ the connecting homomorphism identifies the left term of \eqref{eq:fiber-short} with
$\ker(\pi_k(F)\to\pi_k(E))$. This is the only subgroup in degree $k$ on which the preceding argument still needs information from degree $k+1$ of the base. We can therefore characterize exactly when the upper bound is attained.

\begin{proof}[Proof of Theorem~\ref{cor:critical}]

The general upper bound follows from Proposition~\ref{prop:fib-bound}. Write $(\mathrm F_s)$ for the condition that every $[g]\in\A_R^s(p)$ induces an automorphism of $L$. We prove slightly more. If $(\mathrm F_s)$ holds, then
\[
 \NR(p)\le\min\{k+1,\max\{k,s\}\}.
\]
For a relative $g$ invertible through degree $\max\{k,s\}$, its action on the left term of \eqref{eq:fiber-short} is invertible for $j<k$ by the filtration, and for $j=k$ by $(\mathrm F_s)$. Hence $u$ is invertible through degree $k$, and Proposition~\ref{prop:fib-bound} applies. Conversely, if $\NR(p)\leq k$, every $g\in\A_R^k(p)$ is an equivalence, and its action on $L$ is necessarily invertible. In particular surjectivity of $\pi_{k+1}(p)$ implies $(\mathrm F_k)$. Thus $\NR(p)\le k$ if and only if $(\mathrm F_k)$ holds, which proves the assertion about equality.
\end{proof}

In particular, if $\pi_k(F)\to\pi_k(E)$ is injective, then $\NR(p)\leq k$. For $k=2$ this forces $\NR(p)=0$. The same conclusions hold if $\pi_{k+1}(Y)=0$.

\begin{proof}[Proof of Theorem~\ref{thm:fib-realization}]
In the finite CW category, necessity follows from Theorem~\ref{thm:prime} and the exclusion of one for $\N(F)$. The pair $(0,0)$ is realized by $*\to S^2\xrightarrow{\id} S^2$. For each $a\geq2$, take $S^a\to S^a\times S^2\to S^2$. The projection has a section and is not nullhomotopic.

In the finite-type category, Proposition~\ref{prop:fib-bound} gives all necessary restrictions. The pairs with second entry zero have just been realized. For $3\leq b\leq a+1$, put $K_d=K(\Z,d)$ and choose $m>\max\{a+1,b\}$. The product of the path-space fibration of $K_b$, the identity fibration of $K_m$, and $K_a\to K_a\to *$ gives
\[
K_a\times K_{b-1}\longrightarrow K_a\times PK_b\times K_m
\xrightarrow{p}K_b\times K_m.
\]
All spaces have simply connected finite-type CW homotopy types. The fiber has homotopy concentrated in degrees $a$ and $b-1$, so its absolute number is $a$ (collapse a degree-$a$ factor for the lower bound). Up to homotopy, $p$ is the projection onto $K_m$ followed by the inclusion of that factor. Thus $g$ preserving $p$ is the identity on $\pi_m$, and invertibility on $\pi_b$ suffices for a homotopy equivalence. Collapsing $K_b$ and fixing $K_m$ gives a relative non-equivalence invertible in every smaller degree. Consequently $\NR(p)=b$. The projection is non-nullhomotopic.

Replace $\Z$ by $\Q$ for the rational finite-type classification, and use rationalized sphere product projections for $b=0$.
\end{proof}

In the integral Eilenberg--Mac Lane examples with $b>0$, $(\mathrm F_k)$ is automatic for $b\leq k=a$, since $\pi_{k+1}(Y)=0$. For $b=k+1$, the quotient $L\cong\Z$ admits the zero endomorphism induced by collapsing the $K_b$ factor. Thus the sharper cutoff $k$ and the general cutoff $k+1$ are both optimal for $k\geq3$. When $k=2$, $(\mathrm F_k)$ forces the relative number to be zero while three is attainable without that condition. The distinction with finite CW realizations is essential.

\begin{example}[A relative Sullivan model for the realization]\label{ex:model}
In the rational construction take $3\le b\le a+1$ and $m>a+1$. The path fibration of $K(\Q,b)$ contributes a generator $u$ with $Du=x$, where $x$ represents the fundamental class of the base. Taking the product with the other two fibrations gives the relative model
\[
 (\Lambda(x_b,z_m),0)\longrightarrow
 (\Lambda(x_b,z_m,u_{b-1},w_a),D),\qquad
 Du=x,\quad Dx=Dz=Dw=0.
\]
Subscripts denote degrees. Setting $x=z=0$ gives the fiber model $(\Lambda(u,w),0)$. The pair $(u,x)$ generates a subalgebra with cohomology $\Q$ in degree zero only. Removing this factor gives a minimal representative of $p$,
\[
 (\Lambda(x,z),0)\longrightarrow(\Lambda(z,w),0),
 \qquad x\longmapsto0,\quad z\longmapsto z.
\]
By Corollary~\ref{cor:ratlinear} the secondary relative number is the highest degree of a nonzero kernel of the linear part of this morphism. The only such degree is $b$, so $\NR(p)=b$. The endomorphism killing $x$ and fixing $z$ realizes this value. When $b=a+1$, the relation $Du=x$ identifies the connecting map from $\pi_{a+1}(Y)$ with an isomorphism onto the fiber summand dual to $u$, exactly the subgroup in Theorem~\ref{cor:critical}.
\end{example}

\section{Realization in cofibrations}

If $gi\simeq i$, homotopy extension allows us to choose $g$ fixing $B$ pointwise. We use the induced map of the cofiber to bound $N_R(i)$.

\begin{proof}[Proof of Theorem~\ref{prop:cof-right}]

Suppose $k=\N(C)<\infty$. A $g:X\to X$ with $gi\simeq i$ may be represented by a map of pairs restricting to the identity on $B$. It induces a map $v:C\to C$. Consider the natural exact sequences
\[
0\longrightarrow H_j(X)/\im H_j(i)
\longrightarrow H_j(C)
\longrightarrow\ker H_{j-1}(i)\longrightarrow0
\]
with reduced homology understood. By Lemma~\ref{prop:comparison}, it suffices to test homology. If $g$ induces homology isomorphisms through degree $k$, the induced map of the first term is invertible in that range since it fixes $\im H_j(i)$ pointwise. The last term is fixed, so $v$ is invertible through degree $k$, hence a homotopy equivalence. The long exact sequence then makes $g$ an equivalence. Apply the same result to $X\to C\to\Sigma B$ for the second inequality.
\end{proof}
\begin{proof}[Proof of Theorem~\ref{thm:cof-realization}]
Theorem~\ref{prop:cof-right} gives $\NR(i)\leq\N(C)$, and one is excluded.
The pair $(0,0)$ is realized by $i=\id_{S^2}$. If $a\geq2$ and $b=0$, take a degree-two map $i:S^a\to S^a$. Its cofiber is the Moore space $M(\Z/2,a)$, with absolute number $a$, and any self-map preserving $i$ has degree one. If $a=b\geq2$, take the first inclusion $i:S^m\to S^m\vee S^b$, $m>b$. The cofiber is $S^b$, and the target-relative number of the inclusion is $b$, since the $H_m$ action is fixed and the $b$-sphere may be collapsed. For $2\leq b<a$, choose $m>a$ and take the map
\[
i:S^m\vee S^{a-1}\longrightarrow S^m\vee S^b
\]
which includes the first sphere and is constant on the other. Its cofiber is $S^b\vee S^a$ and the target-relative number is again $b$. All these maps are non-nullhomotopic.

Finite cellular mapping cylinder replacements turn the maps into actual cofibrations without changing their homotopy types or relative numbers.
\end{proof}
\section{Simultaneous realization for the cofiber map}\label{sec:joint}

We construct finite complexes with absolute number two and sphere retracts of arbitrarily high dimension. We will also need to control maps between different summands of a wedge.

\begin{lemma}\label{lem:blocks}
For each $s\geq3$ there is a finite complex $D_s$ containing a retract $S^s$ and an inclusion $D_s\hookrightarrow X_s$ obtained by attaching one $(s+1)$-cell. Write $q_s:X_s\to S^{s+1}$ for the quotient. Then
\begin{enumerate}
\item $H_*(q_s)$ is surjective and $H^*(X_s;\Z)$ is generated by classes in degrees $2,s,s+1$.
\item There exists a self-map of $X_s$ preserving $q_s$, invertible on homology below degree $s$ and of degree three on $H_s(X_s)\cong\Z$.
\item A self-map of $D_s$ invertible on $H_2(-;\F_p)$ is invertible on all mod-$p$ homology, for any prime $p$.
\end{enumerate}
\end{lemma}
\begin{proof}
Put $W=\bigvee_{i=1}^3S_i^2$, with inclusions $x_i$, and write $y$ for the extra sphere in $W\vee S^s$. Let $U$ be the nested bracket of $s-2$ copies of $x_2$ with $x_3$, of homotopy degree $s$. Attach three $(s+2)$-cells along
\[
[x_1,y]+[x_2,U],\qquad [x_2,y],\qquad [x_3,y]
\]
to obtain $D_s$. The pinch onto $S^s$ extends over the cells. All cellular differentials vanish. To form $X_s$, attach a cell along $U$. We can attach this cell first. In $W'=W\cup_U e^{s+1}$ the bracket $[x_2,U]$ vanishes. Changing the top attaching maps by homotopies thus gives an equivalence relative to $W'\vee S^s$ with
\[
X_s'=(W\times S^s)\cup_W W'.
\]
In this description the three top classes are products of the degree-two classes with the degree-$s$ class, by restriction to the product. Inclusion of $D_s$ induces isomorphisms in degrees $2,s,s+2$ in cohomology, so the same product description holds there. The added cell gives a free homology generator mapping to a generator of $H_{s+1}(S^{s+1})$.

Transport $q_s$ to $X_s'$. On $W'\vee S^s$ it is the cell quotient on $W'$ and constant on $S^s$. Its restriction to the product, constant on $W\vee S^s$, factors through $W\wedge S^s=\bigvee_3 S^{s+2}$. On $X_s'$ take the identity on $W'$ and $\id_W\times d_3$ on the product, with $d_3$ of degree three. Composing the map on the smash product with the resulting degree-three maps leaves its homotopy class unchanged since $\pi_{s+2}(S^{s+1})=\Z/2$. The based homotopy pulls back relative to the wedge and glues to the constant homotopy on $W'$. Transport back to $X_s$ to obtain (2).

For (3), fix $p$ and assume the given self-map is invertible on mod-$p$ homology in degree two. Put
\[
V=\pi_2(W),\quad Q=\pi_s(W)/\mathrm{Tor},\quad
L=\pi_{s+1}(W)/\mathrm{Tor},
\]
and the homomorphism $T:V\to L$ given by
\[
T(x_1)=[x_2,U],\quad T(x_2)=T(x_3)=0.
\]
Cellular approximation gives an action $A$ on $V$ and sends $y$ to $dy+z$ modulo torsion, with $z\in Q$. In degree $s$ there are no mixed brackets with $y$. In degree $s+1$ the mixed brackets $[x_i,y]$ are independent over $\Q$ and independent of pure brackets. These statements follow from the free graded Lie algebra on the desuspended sphere classes in rational loop homotopy. By relative Hurewicz, the three relative cells correspond to a basis of relative homotopy in degree $s+2$. Their boundaries are the three displayed attaching classes. Comparing their mixed components and then their pure components by naturality of the relative boundary for $(D_s,W\vee S^s)$ therefore gives the top homology matrix $dA$ and the identity
\[
A_L T A^{-1}+J(z)=dT,\qquad J(z)(x)=[x,z],
\]
over $\Z_{(p)}$, where $A_L$ is induced by the restriction to $W$. Indeed $A$ is invertible over this ring by hypothesis. The actions on $Q,L$ are also invertible over it. To see this, realize the integral adjugate of $A$ on $W$ and compose in either order. The scalar map $\det(A)\,\id$ on $V$ acts on $\pi_j(W)/\mathrm{Tor}$ by $(\det A)^{j-1}$, as follows by rationalization from the free graded Lie algebra description. This scalar is a unit at $p$.

The class of $T$ in the torsion-free quotient of $\operatorname{Hom}(V,L)/\im J$ is nonzero. In the tensor algebra the bracket $[x_2,U]$ contains the word $x_2^{s-1}x_3$ with coefficient a unit up to sign, whereas every word in $[x_1,z]$ contains $x_1$. Naturality of $J$ shows that the displayed identity sends the class of $T$ to $d[T]$ by an automorphism of the localized free module. A nonzero vector and its image have the same $p$-divisibility, so $p\nmid d$. The matrices $A,d,dA$ are thus invertible modulo $p$, proving (3).
\end{proof}

\begin{lemma}\label{lem:wedge-blocks}
Let $B$ be a finite wedge of copies of $D_s$ with possibly different $s\geq3$, of two-spheres, and of one distinguished sphere $S^a$, $a\geq2$. Then $N(B)=a$.
\end{lemma}
\begin{proof}
Collapsing the distinguished sphere gives the lower bound. Suppose $h$ is invertible on integral homology through degree $a$. Fix a prime $p$ and replace $h$ by a positive power inducing the identity modulo $p$ through degree $a$, possible since the groups of automorphisms are finite. Denote the resulting map by $v$. For each block $D_s$ the composite of inclusion, $v$ and projection back to that block is invertible on mod-$p$ homology by Lemma~\ref{lem:blocks}(3).

Work in mod-$p$ cohomology. In positive degrees the quotient by products has generators in degree two, a class $y_i^*$ of degree $s_i$ for each block, and the distinguished sphere class if $a>2$. For $i\ne j$ a degree-two generator $x_j^*$ of block $j$ satisfies $x_j^* y_i^*=0$. Hence $x_j^* v^*(y_i^*)=0$. Since $x_j^* y_j^*\ne0$ and all triple products vanish, the coefficient of $y_j^*$ in $v^*(y_i^*)$ is zero whenever the degrees agree. The diagonal coefficients are units by the preceding paragraph. The distinguished class is fixed. Thus $v^*$ is invertible on indecomposables, and induction on degree gives surjectivity on the cohomology ring. Finite dimensionality gives invertibility. The original $h$ is consequently invertible modulo every prime. Its cone is integrally acyclic by finite generation, proving the assertion.
\end{proof}

\begin{proof}[Proof of Theorem~\ref{thm:joint}]
If $B$ is contractible then $q$ is an equivalence. Otherwise $a\ge2$ and neither relative number can equal one. Exactness and Hurewicz show that $\pi_2(q)$ is onto. Thus $gq\simeq q$ forces $\pi_2(g)=\id$, excluding $c=2$. For the zero triple take $*\to S^2\xrightarrow{\id}S^2$. Fix $a\ge2$.

For $b\geq3$ take the inclusion $D_b\to X_b$ of Lemma~\ref{lem:blocks}. For $b=2$ take $D_2=X_2=S^2$ with identity inclusion, and for $b=0$ set $D_0=X_0=*$. In the latter two cases write $q_b$ for the map to a point. In every case $q_b$ is surjective on homology. For $b=2$ the constant map supplies the lower-bound witness in place of the degree-three map.

To prescribe $c$, let $P=S^a$ if $c=0$, and $P=S^a\vee D_{c-1}$ otherwise. In the latter case let $S^{c-1}\subset P$ be the indicated sphere retract (the entire $D_2$ when $c=3$), and set $Z=P/S^{c-1}$. For $c=0$ take $Z=P$. The quotient $r:P\to Z$ is surjective on homology. Its cofiber $C_r$ is $S^c$ up to homotopy when $c>0$, and contractible otherwise. The map $Z\to C_r$ is nullhomotopic, since for $c>0$ the next map in the Puppe sequence is the suspension of the split inclusion, hence has a left inverse.

Choose $M$ larger than the dimensions of all spaces constructed so far and larger than $a,b,c$. Set $T=Z\times S^M$ and $j:Z\to T$ the first inclusion. Take
\[
B=D_b\vee P\longrightarrow X=X_b\vee T
\]
to be the wedge of the first inclusion above and $jr$. Replace this map by its mapping cylinder inclusion if necessary. This preserves all the numbers under consideration. By Lemma~\ref{lem:wedge-blocks}, $N(B)=a$, omitting the point summand if necessary. The cofiber map is $q=q_b\vee q'$, where $q':T\to C_{jr}$, and it is non-nullhomotopic since it induces an isomorphism in degree $M$.

We explain the splitting needed to compute the target-relative number. Use mapping cones so that $C_r\subset C_{jr}$ with quotient $D=T/Z$. The restriction of $q'$ to $Z$ factors through the nullhomotopic map $Z\to C_r$. Consequently $q'\simeq l\pi$ for some $l:D\to C_{jr}$, where $\pi:T\to D$ is the quotient. If $v:C_{jr}\to D$ collapses $C_r$, then $vl\pi\simeq\pi$. Since $Z\to T$ is split, $\pi_*$ is onto in homology, so $(vl)_*=\id$. The homology sequence now shows that inclusion and $l$ give an equivalence $C_r\vee D\to C_{jr}$ by homological Whitehead. Under this equivalence $q'$ corresponds to $\pi$ followed by inclusion of $D$. Thus the image of $q_*$ contains every summand except the $S^c$ summand when present. A target-relative map fixes this image pointwise. Invertibility through $c$ suffices, and collapsing that sphere gives equality when $c>0$. This proves $\NR(q)=c$, including the case $c=0$.

Finally take $h$ preserving $q$ and invertible on homology through $b$. In cohomology $h^*$ fixes the whole image of $q^*$. This includes the sphere class $z\in H^M(T)$ and all products $uz$ for $u\in H^{>0}(Z)$, since the latter classes restrict trivially to $Z$ and hence come from $D$. For any positive-degree class $w$ of degree less than $M$, multiplication by $z$ detects exactly its $Z$ component by the integral K\"unneth formula. Since $h^*(w)z=h^*(wz)=wz$, the $Z$ component is unchanged. Dually $h_*$ fixes the $Z$ summand pointwise, all groups here being free. In degrees at least $M$ it is already the identity by the relative condition. In lower degrees the quotient action modulo the $Z$ summand is induced by the composite $X_b\to X\xrightarrow{h}X\to X_b$ of inclusion, $h$ and pinch. This composite preserves $q_b$ and is invertible on homology through $b$. For $b\geq3$ it also fixes $H_{b+1}(X_b)$, on which $q_b$ induces an isomorphism. The ring generators in Lemma~\ref{lem:blocks}(1) now imply that it is an equivalence. The cases $b=0,2$ are immediate. Thus $h$ is an equivalence. For $b>0$ extend the lower-bound witness on $X_b$ by the identity on $T$. This proves $\NL(q)=b$ and finishes the construction.
\end{proof}

\begin{corollary}
For any integer $d$ there is a cofibration of simply connected finite CW complexes with non-nullhomotopic $q$ and $\NL(q)-\N(B)=d$. Neither $\NL(q)$ nor $\NR(q)$ admits a finite-valued upper bound depending only on $\N(B)$.
\end{corollary}
\begin{proof}
Choose $a,b\geq2$ with $b-a=d$ and take $c=0$ in Theorem~\ref{thm:joint}. For the second assertion fix $a=2$ and vary $b$ and $c$ independently.
\end{proof}

\end{document}